\documentclass[11pt]{article}
\usepackage{amsmath,amssymb,amsthm}
\usepackage{tikz}
\usepackage{geometry}
\theoremstyle{plain}
\newtheorem{theorem}{Theorem}
\newtheorem{lemma}{Lemma}
\theoremstyle{definition}
\newtheorem{remark}{Remark}

\title{\textbf{An Elementary Derivation of the Fundamental Solution of the Wave Equation in All Dimensions}}

\author{Ming Yang\quad and\quad Xiao-Liu Wang\\
\small School of Mathematics, Southeast University, Nanjing, 210096 P.\,R.\,China\\
\small \texttt{yangming@seu.edu.cn\qquad xlwang@seu.edu.cn}}

\date{}

\begin{document}

\maketitle

\thispagestyle{empty}

\begin{abstract}\noindent
We give an elementary, self-contained derivation of the fundamental solution for the wave equation in every integer dimension. The argument uses only single-variable calculus: spherical coordinates in Fourier space, exponential regularization, and the complex power function. Huygens' principle---sharp wavefronts in odd dimensions, wakes in even ones---is seen to arise from the single-valuedness or branching of $z^{(n-1)/2}$, because the exponent $(n-1)/2$ is an integer when $n$ is odd and a half-integer when $n$ is even (Figure~\ref{fig:branch}). No Bessel functions, special-function identities, the theory of tempered distributions, or radial transform formulas are needed; the only limiting processes used are the classical approximate identities for the Dirac delta, and the passage to the limit is justified by explicit elementary estimates.
\end{abstract}

\medskip\noindent
{\bf AMS Subject Classifications:}\ \ 35L05, 35A08, 42B10.

\medskip\noindent
\textbf{Keywords:}\ \ Fundamental solution, wave equation, Huygens' principle, branch cut, Fourier transform.

\section{Introduction}

The initial-value problem for the $n$-dimensional wave equation
\begin{equation}\label{eq:wave}
\begin{cases}
W_{tt}-a^{2}\Delta W=0, & x\in\mathbb{R}^{n},\ t>0,\\[4pt]
W(x,0)=0,\quad W_{t}(x,0)=\delta(x), & x\in\mathbb{R}^{n},
\end{cases}
\end{equation}
where $a>0$ is the wave speed and $\delta$ denotes the Dirac delta, is the gateway to understanding hyperbolic equations. Its solution---the \emph{fundamental solution}---is the key to understanding one of the most striking phenomena in classical physics: Huygens' principle holds in odd space dimensions but fails in even ones. The one-dimensional case $n=1$ is classical and elementary; our focus is on $n\geq2$.\smallskip

Among the four fundamental equations of mathematical physics, the wave equation is the one whose fundamental solution is hardest to reach by elementary means, and the reason can be stated precisely. The heat equation requires nothing beyond its explicit Gaussian multiplier. The Laplace equation costs one step: radial symmetry reduces the problem to the Euler equation $u''+(n-1)u'/r=0$, whose general solution is explicit, and the single remaining constant is fixed by a flux through a small sphere---the classical argument given in every textbook. The Helmholtz equation costs the same step plus a genuine selection: the normalization is still decided by the Laplacian part alone---the lower-order term $k^{2}u$ contributes nothing to the flux as the sphere shrinks, so no special-function identity is needed to fix the constant---but a condition at infinity, the radiation condition, is now indispensable for selecting the outgoing solution, since neither oscillatory branch decays. The wave equation enjoys none of these conveniences: its radial reduction, the Euler--Poisson--Darboux equation, has no closed-form general solution; its singularity is spread over the light cone rather than concentrated at a point, so no small-sphere flux argument can fix the normalization; and the answer is a distribution, of an order that grows with the dimension, which for even $n\geq4$ is not even locally integrable. To our knowledge, no other classical equation opposes all three obstructions at once, and each obstruction has been answered by a substantial theory.\smallskip

The explicit formulas for the fundamental solution are classical; they can be found, together with the Riesz distributions from which they derive, in \cite{Riesz1949,Hormander1983}, the generalized-function machinery behind them is developed in \cite{GelfandShilov1964}, and they are surveyed in \cite{OrtnerWagner2015}. The classical derivations may be read as three answers to the three obstructions. (i)~\emph{Spherical means and Hadamard's method of descent} \cite{Hadamard1923,John1955,Evans2010}: the spherical mean satisfies the Euler--Poisson--Darboux equation, which reduces to the one-dimensional wave equation when $n$ is odd, while even dimensions are reached by descending from $n+1$ dimensions---an ingenious route that manufactures lower-dimensional solutions from higher-dimensional ones precisely because the radial equation cannot be integrated directly. (ii)~\emph{Bessel functions} \cite{CourantHilbert1962}: the angular integral is recognized as $J_{\nu}(r|x|)$ and known identities finish the job; this is the machinery that the radial equation itself suggests. (iii)~\emph{Fourier-transform methods}: Folland \cite{Folland2009} invokes the $n$-dimensional radial transform to eliminate the angular variables at once, reaching a formula from which the parity dichotomy can be read off; Stein and Shakarchi \cite{SteinShakarchi2003} and Torchinsky \cite{Torchinsky2011} identify the multiplier $\sin(t|\xi|)/|\xi|$ as the transform of a sphere. These methods were never only about the fundamental solution: spherical means solve the full Cauchy problem, and the effort to give meaning to the even-dimensional densities was among the forces that shaped the theory of distributions. Each approach pays a natural price---differential identities, special-function theory, or tempered distributions---for the obstruction it removes.\smallskip

Our goal is more modest: we concentrate on the fundamental solution only, i.e.\ the single multiplier \eqref{eq:fourier-solution} with constant initial velocity. Since the fundamental solution is the building block from which all solutions of the linear equation are assembled, this restriction entails no loss of generality, yet it allows us to bypass the machinery of distributions almost entirely. The idea of regularizing a divergent Fourier integral by a damping factor $e^{-\varepsilon r}$ is classical, and the closed form of the angular integral in Lemma~\ref{lem:recurrence} is itself old (a classical tabulated integral, see \cite[Chap.~3]{GR2015}). What we have not seen recorded in exactly this form is the observation that once spherical coordinates are introduced in Fourier space and the \emph{radial} variable is integrated \emph{first}, the angular integral reduces, in every integer dimension $n\ge 2$, to an elementary two-step recurrence (Lemma~\ref{lem:recurrence}), proved by nothing more than the Weierstrass substitution and the Wallis integral. No Bessel functions, no advanced special-function identities, no radial transform formulas, no tempered distributions, and no prior knowledge of Kirchhoff's formula are needed; the only distributional facts used are the classical approximate identities for the Dirac delta, and the only limit passages are justified by explicit estimates (Remark~\ref{rem:ui}). The parity dichotomy is visible in the jump of the complex power $z^{(n-1)/2}$ across the negative real axis.\smallskip

The contrast with the preceding methods can be summarized in one line: the spherical-means method is geometric, the Bessel-function method is analytic, Folland's is spectral, and the Stein--Shakarchi--Torchinsky method is distributional; ours is computational. By choosing the order of integration carefully---radial first, angular second---the entire calculation stays within single-variable calculus, the angular integral is evaluated explicitly as a function of $r=|x|$, and the branch cut responsible for Huygens' principle is encountered inside a one-variable computation that fits comfortably on one board in dimensions two and three.

\section{A unified elementary derivation}

Taking the spatial Fourier transform of \eqref{eq:wave} gives the ordinary differential equation
\[
\widehat{W}_{tt}+a^{2}|\omega|^{2}\widehat{W}=0,\qquad
\widehat{W}(\omega,0)=0,\quad \widehat{W}_{t}(\omega,0)=1,
\]
whose solution is
\begin{equation}\label{eq:fourier-solution}
\widehat{W}(\omega,t)=\frac{\sin(at|\omega|)}{a|\omega|}.
\end{equation}
Inverting the transform yields
\begin{equation}\label{eq:inversion}
W(x,t)=\frac{1}{(2\pi)^{n}}\int_{\mathbb{R}^{n}}
\frac{\sin(at|\omega|)}{a|\omega|}\,e^{i\omega\cdot x}\,d\omega.
\end{equation}
Our goal is to evaluate \eqref{eq:inversion} explicitly for every integer $n\geq2$.

\subsection{Spherical coordinates}

By rotational symmetry we align $x$ with the first coordinate axis and write $x=(|x|,0,\dots,0)$. In spherical coordinates the volume element is $d\omega=r^{n-1}\,dr\,d\Omega_{n-1}$, where $d\Omega_{n-1}$ is the surface element on the unit sphere $S^{n-1}$. Because the integrand depends only on the angle $\theta$ between $\omega$ and $x$, the integration over the remaining $n-2$ angles contributes the surface area of $S^{n-2}$,
\[
\omega_{n-2}=\frac{2\pi^{(n-1)/2}}{\Gamma\bigl((n-1)/2\bigr)},
\]
and we obtain
\begin{equation}\label{eq:spherical}
W(x,t)=\frac{\omega_{n-2}}{(2\pi)^{n}a}
\int_{0}^{\infty}\!\!r^{n-2}\sin(atr)
\biggl(\int_{0}^{\pi}e^{ir|x|\cos\theta}\sin^{n-2}\theta\,d\theta\biggr)dr.
\end{equation}

\subsection{Regularization}

The remaining integral over the radial variable $r$ does not converge in the ordinary sense because the integrand has modulus one. We regularize by inserting a factor $e^{-\varepsilon r}$ with $\varepsilon>0$, compute the resulting absolutely convergent integral, and then let $\varepsilon\to0^{+}$. Since $e^{-\varepsilon|\omega|}\to1$ as a multiplier on tempered distributions, the regularized functions $W_{\varepsilon}(x,t)$ converge to $W$ in the sense of distributions; every limit computed below is therefore the distributional limit of smooth functions. Moreover, the only distributional limits we shall need are the classical approximate identities for the Dirac delta (the Poisson kernel and its first derivative), recalled where they are used. Writing $\sin(atr)=(e^{iatr}-e^{-iatr})/2i$ and using
\[
\int_{0}^{\infty}r^{n-2}\,e^{(-\varepsilon\pm iat+i|x|\cos\theta)r}\,dr
=\frac{\Gamma(n-1)}{\bigl(\varepsilon\mp iat-i|x|\cos\theta\bigr)^{\,n-1}},
\]
valid because $\operatorname{Re}(\varepsilon\mp iat-i|x|\cos\theta)=\varepsilon>0$, we obtain
\begin{equation}\label{eq:split}
W(x,t)=\frac{\omega_{n-2}\,\Gamma(n-1)}{2i(2\pi)^{n}a}
\lim_{\varepsilon\to0^{+}}\bigl(I^{(n)}_{+}-I^{(n)}_{-}\bigr),
\end{equation}
where
\begin{equation}\label{eq:angular}
I^{(n)}_{\pm}=\int_{0}^{\pi}
\frac{\sin^{n-2}\theta}{\bigl(\varepsilon\mp iat-i|x|\cos\theta\bigr)^{\,n-1}}\,d\theta.
\end{equation}

\subsection{The angular integral}

For complex constants $A,B$ with $A^{2}\neq B^{2}$, define
\begin{equation}\label{eq:In-def}
\mathcal{I}_{n}(A,B):=\int_{0}^{\pi}\frac{\sin^{n-2}\theta}{(A+B\cos\theta)^{\,n-1}}\,d\theta
=\int_{-1}^{1}\frac{(1-u^{2})^{\frac{n-3}{2}}}{(A+Bu)^{\,n-1}}\,du.
\end{equation}
The following recurrence is the key to the $n$-dimensional computation.

\begin{lemma}\label{lem:recurrence}
For every integer $n\geq 4$,
\begin{equation}\label{eq:recurrence}
\mathcal{I}_{n}(A,B)=\frac{n-3}{(n-2)(A^{2}-B^{2})}\,\mathcal{I}_{n-2}(A,B).
\end{equation}
Consequently,
\begin{equation}\label{eq:closed-form}
\mathcal{I}_{n}(A,B)=C_{n}\,(A^{2}-B^{2})^{-\frac{n-1}{2}},
\qquad
C_{n}=\frac{\sqrt{\pi}\,\Gamma\!\bigl(\tfrac{n-1}{2}\bigr)}{\Gamma\bigl(\tfrac{n}{2}\bigr)}.
\end{equation}
\end{lemma}

\begin{proof}
We give an elementary proof that uses only the Weierstrass substitution and the Wallis integral.

\medskip\noindent\textbf{Step 1. Weierstrass substitution.}
Set $t=\tan(\theta/2)$, so that
\[
\sin\theta=\frac{2t}{1+t^{2}},\qquad
\cos\theta=\frac{1-t^{2}}{1+t^{2}},\qquad
d\theta=\frac{2\,dt}{1+t^{2}}.
\]
Then $A+B\cos\theta=\frac{(A+B)+(A-B)t^{2}}{1+t^{2}}$, and a short calculation gives
\begin{equation}\label{eq:In-weierstrass}
\mathcal{I}_{n}(A,B)=2^{\,n-1}\int_{0}^{\infty}
\frac{t^{\,n-2}}{\bigl[(A+B)+(A-B)t^{2}\bigr]^{\,n-1}}\,dt.
\end{equation}
Write $\alpha=A+B$ and $\beta=A-B$ (so that $\alpha\beta=A^{2}-B^{2}$), and substitute $t=\sqrt{\alpha/\beta}\,u$. Then
\begin{equation}\label{eq:In-Kn}
\mathcal{I}_{n}(A,B)=\frac{2^{\,n-1}}{(A^{2}-B^{2})^{\frac{n-1}{2}}}\,K_{n},
\qquad
K_{n}:=\int_{0}^{\infty}\frac{u^{\,n-2}}{(1+u^{2})^{\,n-1}}\,du.
\end{equation}

\medskip\noindent\textbf{Step 2. The recurrence for  $K_{n}$.}
Set $u=\tan\phi$ with $0<\phi<\pi/2$. Then $du=\sec^{2}\phi\,d\phi$ and $1+u^{2}=\sec^{2}\phi$, so
\[
K_{n}=\int_{0}^{\pi/2}\frac{\tan^{n-2}\phi}{\sec^{2n-2}\phi}\sec^{2}\phi\,d\phi
=\int_{0}^{\pi/2}\sin^{n-2}\phi\,\cos^{n-2}\phi\,d\phi
=\frac{1}{2^{\,n-2}}\int_{0}^{\pi/2}\sin^{n-2}\psi\,d\psi.
\]
The Wallis recurrence immediately yields
\begin{equation}\label{eq:Kn-recurrence}
K_{n}=\frac{n-3}{4(n-2)}\,K_{n-2}.
\end{equation}

\medskip\noindent\textbf{Step 3. The recurrence for $\mathcal{I}_{n}$.}
From \eqref{eq:In-Kn} and \eqref{eq:Kn-recurrence},
\[
\mathcal{I}_{n}(A,B)=\frac{2^{\,n-1}}{(A^{2}-B^{2})^{\frac{n-1}{2}}}\cdot\frac{n-3}{4(n-2)}\,K_{n-2}.
\]
But \eqref{eq:In-Kn} with $n$ replaced by $n-2$ gives
\[
K_{n-2}=\frac{(A^{2}-B^{2})^{\frac{n-3}{2}}}{2^{\,n-3}}\,\mathcal{I}_{n-2}(A,B).
\]
Substituting and simplifying yields exactly \eqref{eq:recurrence}. Iterating and using the elementary values $\mathcal{I}_{2}=\pi/\sqrt{A^{2}-B^{2}}$ and $\mathcal{I}_{3}=2/(A^{2}-B^{2})$ (the first from the standard arctangent formula, the second from the substitution $u=\cos\theta$) gives \eqref{eq:closed-form}. \qedhere
\end{proof}

Now Lemma~\ref{lem:recurrence} with $A_{\pm}=\varepsilon\mp iat$ and $B=-i|x|$ gives $A_{\pm}^{2}-B^{2}=(\varepsilon\mp iat)^{2}+|x|^{2}$, so we obtain
\begin{equation}\label{eq:Ipm-closed}
I^{(n)}_{\pm}=C_{n}\,\bigl[(\varepsilon\mp iat)^{2}+|x|^{2}\bigr]^{-\frac{n-1}{2}},\ \ \ n\geq2.
\end{equation}
The decisive observation is that the exponent $-(n-1)/2$ is an integer when $n$ is odd and a negative half-integer when $n$ is even---that is, the exponent of $z^{(n-1)/2}$ in the equivalent form $z^{-(n-1)/2}=(z^{(n-1)/2})^{-1}$ is an integer exactly when $n$ is odd.

\subsection{The explicit fundamental solution}

Substituting \eqref{eq:Ipm-closed} into \eqref{eq:split} gives
\begin{equation}\label{eq:almost-done}
W(x,t)=\frac{\omega_{n-2}\,\Gamma(n-1)\,C_{n}}{2i(2\pi)^{n}a}
\lim_{\varepsilon\to0^{+}}
\Bigl\{
\bigl[(\varepsilon-iat)^{2}+|x|^{2}\bigr]^{-\frac{n-1}{2}}
-\bigl[(\varepsilon+iat)^{2}+|x|^{2}\bigr]^{-\frac{n-1}{2}}
\Bigr\}.
\end{equation}
The remaining analysis depends entirely on the parity of $n$. We work out the cases $n=2$ and $n=3$ in full detail; the general pattern will then be clear.

\medskip\noindent\textbf{The case $n=2$.} Here $\omega_{0}=2$, $\Gamma(1)=1$, and $C_{2}=\pi$, so the prefactor in \eqref{eq:split} is $1/(4\pi^{2}ai)$. From \eqref{eq:Ipm-closed} with $n=2$,
\[
I^{(2)}_{\pm}=\frac{\pi}{\sqrt{(\varepsilon\mp iat)^{2}+|x|^{2}}}.
\]
As $\varepsilon\to0^{+}$ the quantity $(\varepsilon\mp iat)^{2}+|x|^{2}$ approaches $|x|^{2}-a^{2}t^{2}$. If $|x|>at$ this is a positive real number, and the two square roots tend to the same value $\sqrt{|x|^{2}-a^{2}t^{2}}$, so $I_{+}-I_{-}\to0$.
If $|x|<at$, set $L=a^{2}t^{2}-|x|^{2}>0$. Then $(\varepsilon\mp iat)^{2}+|x|^{2}$ approaches the negative real number $-L$ from the lower and upper half-planes, respectively. To see why the square roots jump, write
\[
(\varepsilon-iat)^{2}+|x|^{2}
=(\varepsilon^{2}-a^{2}t^{2}+|x|^{2})-2i\varepsilon at
=-L-2i\varepsilon at+\varepsilon^{2}.
\]
For small $\varepsilon>0$ this point lies in the \emph{lower} half-plane (negative imaginary part). Similarly,
\[
(\varepsilon+iat)^{2}+|x|^{2}=-L+2i\varepsilon at+\varepsilon^{2}
\]
lies in the \emph{upper} half-plane. Now recall that the principal branch of $\sqrt{z}$ is defined by $-\pi<\arg z\leq\pi$ with the branch cut along the negative real axis. As a point $z$ approaches the negative real number $-L$ from the upper half-plane, $\arg z\to\pi$ and
\[
\sqrt{z}\to\sqrt{L}\,e^{i\pi/2}=+i\sqrt{L}.
\]
As $z$ approaches $-L$ from the lower half-plane, $\arg z\to-\pi$ and
\[
\sqrt{z}\to\sqrt{L}\,e^{-i\pi/2}=-i\sqrt{L}.
\]
Therefore the two square roots jump in opposite directions:
\begin{align}
\lim_{\varepsilon\to0^{+}}\sqrt{(\varepsilon-iat)^{2}+|x|^{2}}&=-i\sqrt{L},\label{eq:sqrt-jump-1}\\
\lim_{\varepsilon\to0^{+}}\sqrt{(\varepsilon+iat)^{2}+|x|^{2}}&=+i\sqrt{L}.\label{eq:sqrt-jump-2}
\end{align}
Therefore
\begin{equation}\label{eq:limit-n2}
\lim_{\varepsilon\to0^{+}}(I^{(2)}_{+}-I^{(2)}_{-})
=\pi\biggl(\frac{1}{-i\sqrt{L}}-\frac{1}{+i\sqrt{L}}\biggr)
=\pi\cdot\frac{2i}{\sqrt{L}}
=\frac{2\pi i}{\sqrt{a^{2}t^{2}-|x|^{2}}}.
\end{equation}
Substituting into \eqref{eq:split} gives
\[
W(x,t)=\frac{1}{4\pi^{2}ai}\cdot\frac{2\pi i}{\sqrt{a^{2}t^{2}-|x|^{2}}}
=\frac{1}{2\pi a\sqrt{a^{2}t^{2}-|x|^{2}}},\qquad |x|<at.
\]
Combining the two cases and using the Heaviside function $H$, we obtain
\begin{equation}\label{eq:n2-final}
W_{2}(x,t)=\frac{H(at-|x|)}{2\pi a\sqrt{a^{2}t^{2}-|x|^{2}}}.
\end{equation}

\begin{remark}[Convergence of the regularized family]\label{rem:ui}
It remains to justify that the pointwise limit \eqref{eq:n2-final} is also the limit in the sense of distributions. No single integrable function dominates $[(\varepsilon\mp iat)^{2}+r^{2}]^{-1/2}$ pointwise: on the cone $\{r=at\}$ its modulus blows up like $\varepsilon^{-1/2}$. The blow-up is nevertheless harmless, because the region where it is large is thin. Writing $D=a^{2}t^{2}-r^{2}$ and $z_{\varepsilon}^{\pm}=(\varepsilon\mp iat)^{2}+r^{2}$, a short expansion gives
\[
|z_{\varepsilon}^{\pm}|^{2}-\frac{1}{4}\bigl(D^{2}+4\varepsilon^{2}a^{2}t^{2}\bigr)
=\frac{3}{4}\Bigl(D-\frac{4}{3}\varepsilon^{2}\Bigr)^{2}
+\varepsilon^{2}\Bigl(3a^{2}t^{2}-\frac{\varepsilon^{2}}{3}\Bigr)>0
\qquad(0<\varepsilon<at),
\]
so that
\begin{equation}\label{eq:ui-bound}
\bigl|(z_{\varepsilon}^{\pm})^{-1/2}\bigr|\le\sqrt{2}\,\bigl(D^{2}+4\varepsilon^{2}a^{2}t^{2}\bigr)^{-1/4}.
\end{equation}
Fix $\delta\in(0,at)$ and split the radial integration into $r\le at-\delta$, $at-\delta<r<at$, and $at\le r\le R$ (convergence in $L^{1}_{\mathrm{loc}}$ is all we need, so $r$ may be truncated at any fixed $R$). On the first and third regions the bound \eqref{eq:ui-bound} shows that $(z_{\varepsilon}^{\pm})^{-1/2}$ stays bounded by a constant depending only on $\delta$ and $at$; since $z_{\varepsilon}^{\pm}$ converges there uniformly to a limit bounded away from $0$, the convergence of $(z_{\varepsilon}^{\pm})^{-1/2}$ is uniform, and the corresponding integrals converge to the integrals of the limit. On the middle region, $D(r)=(at-r)(at+r)\ge at\,(at-r)$, so with $u=at-r$,
\[
\int_{at-\delta}^{at}\bigl|(z_{\varepsilon}^{\pm})^{-1/2}\bigr|\,r\,dr
\le \sqrt{2at}\int_{0}^{\delta}\bigl(u^{2}+4\varepsilon^{2}\bigr)^{-1/4}\,du
\le \sqrt{2at}\,\bigl(\sqrt{2\varepsilon}+2\sqrt{\delta}\bigr),
\]
because $(u^{2}+4\varepsilon^{2})^{-1/4}\le(2\varepsilon)^{-1/2}$ on $[0,2\varepsilon]$ and $(u^{2}+4\varepsilon^{2})^{-1/4}\le u^{-1/2}$ on $[2\varepsilon,\delta]$. The right-hand side is $O(\sqrt{\delta})$ uniformly in $\varepsilon$, so first letting $\varepsilon\to0^{+}$ and then $\delta\to0^{+}$ shows that $W_{\varepsilon}\to W_{2}$ in $L^{1}_{\mathrm{loc}}$, in particular distributionally.
\end{remark}

\medskip\noindent\textbf{The case $n=3$.} Here $\omega_{1}=2\pi$, $\Gamma(2)=1$, and $C_{3}=2$, so the prefactor in \eqref{eq:split} is $1/(8\pi^{2}ai)$. From \eqref{eq:Ipm-closed} with $n=3$,
\[
I^{(3)}_{\pm}=\frac{2}{(\varepsilon\mp iat)^{2}+|x|^{2}}.
\]
Writing each term as a difference of simple poles,
\begin{align*}
I_{+}&=\frac{2}{(\varepsilon-iat-i|x|)(\varepsilon-iat+i|x|)}\\
&=\frac{1}{i|x|}\biggl(\frac{1}{\varepsilon-iat-i|x|}-\frac{1}{\varepsilon-iat+i|x|}\biggr),\\
I_{-}&=\frac{1}{i|x|}\biggl(\frac{1}{\varepsilon+iat-i|x|}-\frac{1}{\varepsilon+iat+i|x|}\biggr).
\end{align*}
Thus $I_{+}-I_{-}$ is the sum of four terms. As $\varepsilon\to0^{+}$, the first and fourth terms tend to opposite purely imaginary numbers and cancel; the second and third terms become
\[
-\frac{1}{i|x|}\biggl(\frac{1}{\varepsilon-i(at-|x|)}+\frac{1}{\varepsilon+i(at-|x|)}\biggr)
=-\frac{1}{i|x|}\cdot\frac{2\varepsilon}{\varepsilon^{2}+(at-|x|)^{2}}.
\]
The limit is the classical Poisson kernel, the best-known approximate identity for the Dirac delta. In the sense of distributions,
\begin{equation}\label{eq:poisson-delta}
\lim_{\varepsilon\to0^{+}}\frac{\varepsilon}{\varepsilon^{2}+\alpha^{2}}=\pi\,\delta(\alpha).
\end{equation}
Applying \eqref{eq:poisson-delta} with $\alpha=at-|x|$, we have
\begin{equation}\label{eq:limit-n3}
\lim_{\varepsilon\to0^{+}}\bigl(I_{+}^{(3)}-I_{-}^{(3)}\bigr)
=\frac{2\pi i}{|x|}\,\delta(at-|x|).
\end{equation}
Substituting into \eqref{eq:almost-done} gives
\begin{equation}\label{eq:n3-final}
W_3(x,t)=\frac{\delta(|x|-at)}{4\pi a|x|}.
\end{equation}

\begin{theorem}
Let $n\geq2$. The fundamental solution of the $n$-dimensional wave equation \eqref{eq:wave} is
\begin{equation}\label{eq:final-even}
W_{n}(x,t)=\frac{(-1)^{(n-2)/2}\,(n-3)!!}{(2\pi)^{n/2}\,a}\,
\frac{H(at-|x|)}{\bigl(a^{2}t^{2}-|x|^{2}\bigr)^{(n-1)/2}}
\qquad\text{($n$ even)},
\end{equation}
and
\begin{equation}\label{eq:final-odd}
W_{n}(x,t)=\frac{1}{2^{(n+1)/2}\,\pi^{(n-1)/2}\,a}\,
\left(-\frac{1}{|x|}\,\frac{\partial}{\partial|x|}\right)^{\!(n-3)/2}
\frac{\delta(at-|x|)}{|x|}
\qquad\text{($n$ odd)}.
\end{equation}
Here and below double factorials use the standard convention $(-1)!!:=1$ (this value occurs for $n=2$ in \eqref{eq:final-even} and for $m=1$ in the proof below).
\end{theorem}

\begin{proof}
\medskip\noindent(i)~\emph{Even dimensions $n=2m$.}
From the elementary identity
\[
\frac{1}{\bigl[(\varepsilon\mp iat)^{2}+r^{2}\bigr]^{m-1/2}}
=\frac{(-1)^{m-1}}{(2m-3)!!}
\left(\frac{1}{r}\,\frac{\partial}{\partial r}\right)^{m-1}
\frac{1}{\sqrt{(\varepsilon\mp iat)^{2}+r^{2}}},
\qquad r=|x|>0,
\]
and $I_{\pm}^{(2)}=\pi/\sqrt{(\varepsilon\mp iat)^{2}+r^{2}}$,
\[
I_{\pm}^{(2m)}
=\frac{(-1)^{m-1}}{2^{m-1}(m-1)!}
\left(\frac{1}{r}\,\frac{\partial}{\partial r}\right)^{m-1}I_{\pm}^{(2)}.
\]
Hence
\[
I_{+}^{(2m)}-I_{-}^{(2m)}
=\frac{(-1)^{m-1}}{2^{m-1}(m-1)!}
\left(\frac{1}{r}\,\frac{\partial}{\partial r}\right)^{m-1}
\bigl(I_{+}^{(2)}-I_{-}^{(2)}\bigr).
\]
From \eqref{eq:limit-n2} we know that, in the region $|x|<at$,
\[
\lim_{\varepsilon\to0^{+}}\bigl(I_{+}^{(2)}-I_{-}^{(2)}\bigr)
=\frac{2\pi i}{\sqrt{a^{2}t^{2}-r^{2}}}.
\]
A straightforward induction shows that
\[
\left(\frac{1}{r}\,\frac{\partial}{\partial r}\right)^{m-1}
\frac{1}{\sqrt{a^{2}t^{2}-r^{2}}}
=(2m-3)!!\,
\bigl(a^{2}t^{2}-r^{2}\bigr)^{-(2m-1)/2}
\]
(pointwise for $r<at$; distributionally on the whole space this identity is precisely the content of Remark~\ref{rem:fp}), and therefore
\[
\lim_{\varepsilon\to0^{+}}\bigl(I_{+}^{(2m)}-I_{-}^{(2m)}\bigr)
=\frac{(-1)^{m-1}\,2\pi i\,(2m-3)!!}{2^{m-1}(m-1)!\,
\bigl(a^{2}t^{2}-r^{2}\bigr)^{m-1/2}}.
\]
The prefactor in \eqref{eq:almost-done} is
\[
\frac{\omega_{2m-2}\Gamma(2m-1)}{2i(2\pi)^{2m}a}
=\frac{2^{m}\pi^{m-1}(2m-2)!}{2i(2m-3)!!\,2^{2m}\pi^{2m}a}
=\frac{(m-1)!}{i4\pi^{m+1}a}.
\]
Multiplying the two contributions gives
\[
W_{2m}(x,t)=\frac{(m-1)!}{i4\pi^{m+1}a}\cdot
\frac{(-1)^{m-1}\,2\pi i\,(2m-3)!!}{2^{m-1}(m-1)!\,
\bigl(a^{2}t^{2}-|x|^{2}\bigr)^{m-1/2}}
=\frac{(-1)^{m-1}(2m-3)!!}{2^{m}\pi^{m}a\,
\bigl(a^{2}t^{2}-|x|^{2}\bigr)^{m-1/2}}.
\]
Since $m=n/2$, this is exactly \eqref{eq:final-even}.

\medskip\noindent(ii)~\emph{Odd dimensions $n=2m+1$.}
From the elementary identity
\[
\frac{1}{\bigl[(\varepsilon\mp iat)^{2}+r^{2}\bigr]^{m}}
=\frac{(-1)^{m-1}}{2^{m-1}(m-1)!}
\left(\frac{1}{r}\,\frac{\partial}{\partial r}\right)^{m-1}
\frac{1}{(\varepsilon\mp iat)^{2}+r^{2}},
\qquad r>0,
\]
together with $I_{\pm}^{(3)}=2\bigl[(\varepsilon\mp iat)^{2}+r^{2}\bigr]^{-1}$, we obtain
\[
I_{\pm}^{(2m+1)}
=\frac{(-1)^{m-1}}{(2m-1)!!}
\left(\frac{1}{r}\,\frac{\partial}{\partial r}\right)^{m-1}I_{\pm}^{(3)}.
\]
Hence
\[
I_{+}^{(2m+1)}-I_{-}^{(2m+1)}
=\frac{(-1)^{m-1}}{(2m-1)!!}
\left(\frac{1}{r}\,\frac{\partial}{\partial r}\right)^{m-1}
\bigl(I_{+}^{(3)}-I_{-}^{(3)}\bigr).
\]
From \eqref{eq:limit-n3} we already know that, in the sense of distributions,
\[
\lim_{\varepsilon\to0^{+}}\bigl(I_{+}^{(3)}-I_{-}^{(3)}\bigr)
=\frac{2\pi i}{r}\,\delta(at-r).
\]
Applying the operator $\bigl(\frac{1}{r}\partial_{r}\bigr)^{m-1}$ to the regularized
functions and passing to the limit $\varepsilon\to0^{+}$ (the interchange of the
operator with the limit is legitimate; see Remark~\ref{rem:interchange}), we obtain
\[
\lim_{\varepsilon\to0^{+}}\bigl(I_{+}^{(2m+1)}-I_{-}^{(2m+1)}\bigr)
=\frac{2\pi i\,(-1)^{m-1}}{(2m-1)!!}
\left(\frac{1}{r}\,\frac{\partial}{\partial r}\right)^{m-1}
\frac{\delta(at-r)}{r}.
\]
The prefactor in \eqref{eq:almost-done} is
\[
\frac{\omega_{2m-1}\Gamma(2m)}{2i(2\pi)^{2m+1}a}
=\frac{2\pi^{m}(2m-1)!}{2i\Gamma(m)2^{2m+1}\pi^{2m+1}a}
=\frac{(2m-1)!!}{i2^{m+2}\pi^{m+1}a}.
\]
Multiplying the two contributions gives
\[
\begin{aligned}
W_{2m+1}(x,t)
&=\frac{(2m-1)!!}{i2^{m+2}\pi^{m+1}a}\cdot
\frac{2\pi i\,(-1)^{m-1}}{(2m-1)!!}
\left(\frac{1}{r}\,\frac{\partial}{\partial r}\right)^{m-1}
\frac{\delta(at-r)}{r}\\
&=\frac{1}{2^{m+1}\pi^{m}a}\,
\left(-\frac{1}{r}\,\frac{\partial}{\partial r}\right)^{m-1}
\frac{\delta(at-r)}{r}.
\end{aligned}
\]
Since $m=(n-1)/2$, this is exactly \eqref{eq:final-odd}. \qedhere
\end{proof}

\begin{remark}[Even dimensions $n\ge4$]\label{rem:fp}
For $n=2m\geq4$ the density in \eqref{eq:final-even} is not locally integrable: near $|x|=at$ it behaves like $(a^{2}t^{2}-|x|^{2})^{-(2m-1)/2}$ with $(2m-1)/2\geq3/2$. In these dimensions \eqref{eq:final-even} is to be read as the distribution
\begin{equation}\label{eq:even-from-two}
W_{2m}
=\frac{(-1)^{m-1}\,\omega_{2m-2}\,\Gamma(2m-1)}
{2^{m}\,(m-1)!\,(2\pi)^{2m-2}}
\left(\frac{1}{r}\,\frac{\partial}{\partial r}\right)^{\!m-1} W_{2},
\qquad r=|x|,
\end{equation}
where $\frac1r\partial_r$ acts in the distributional sense---a legitimate object, since $W_2$ is a locally integrable function. This is not merely an interpretation: for every $\varepsilon>0$ the identity in the proof above gives $W_{2m,\varepsilon}=c\,\bigl(\frac1r\partial_r\bigr)^{m-1}W_{2,\varepsilon}$ with the constant in \eqref{eq:even-from-two}, and $W_{2,\varepsilon}\to W_2$ in $L^1_{\mathrm{loc}}$ by Remark~\ref{rem:ui}. Pairing \eqref{eq:even-from-two} with a radial test function $\varphi\in C_c^{\infty}(\mathbb{R}^{2m})$ and integrating by parts $m-1$ times yields the integral of the density in \eqref{eq:final-even} against $\varphi$, understood as a Hadamard finite part. No additional terms supported on the cone $\{|x|=at\}$ appear: in the normal variable $s=at-r$ the two-dimensional density has the form $s_+^{-1/2}g$ with $g$ smooth and nonvanishing near the cone, and the classical rule $(s_+^{\lambda})'=\lambda\,\mathrm{Fp}\,(s_+^{\lambda-1})$ shows that such terms are generated only when $\lambda$ is a nonnegative integer, never for $\lambda=-1/2$ \cite{GelfandShilov1964}. For $n=2$ ($m=1$) no finite part is needed, and \eqref{eq:final-even} is an ordinary locally integrable function.
\end{remark}

\begin{remark}[Passing to the limit under $\frac1r\partial_r$]\label{rem:interchange}
In the odd-dimensional part of the proof, $\bigl(\frac1r\partial_r\bigr)^{m-1}$ is applied to the regularized functions before $\varepsilon\to0^{+}$ is taken. This interchange is legitimate. For $\varepsilon>0$ all functions are smooth, so pairing with a test function $\varphi$ and integrating by parts $m-1$ times moves the operator onto $\varphi$; what remains is the pairing of $I_+^{(3)}-I_-^{(3)}$ against the smooth function $\bigl(\frac1r\partial_r\bigr)^{m-1}\varphi$ (up to the bounded volume factor $r^{2m}$). The three-dimensional case then supplies the limit \eqref{eq:limit-n3}, and the whole computation is performed on the regularized family before passing to $\varepsilon\to0^{+}$. The same argument, applied to the two-dimensional family, justifies the interchange used in Remark~\ref{rem:fp}.
\end{remark}

\subsection{Why Huygens' principle is a theorem about branch cuts}

The standard explanations of Huygens' principle are geometric or analytic. In three dimensions one argues that initial data on a sphere determines the solution on the light cone; in two dimensions the ``missing'' dimension is blamed for the wake. These explanations are correct but they treat the odd--even dichotomy as a fact of geometry. Our derivation shows that the dichotomy is not geometric at all. It is a consequence of the complex power function $z^{\alpha}$.\smallskip

To see this, observe that every step of our derivation is identical in odd and even dimensions until the very last limit. The radial integration in Fourier space, the Weierstrass substitution, the trigonometric substitution that brings the angular integral to the Wallis integral, and the recurrence relation that lowers the dimension by two at each step are all completely dimension-independent. The only place where the parity of $n$ enters is in the exponent
\[
\alpha=-\frac{n-1}{2}
\]
of the complex power $z^{\alpha}$ in \eqref{eq:almost-done}.\smallskip

When $n$ is odd, $\alpha$ is a negative integer. The function $z^{\alpha}$ is single-valued on the punctured complex plane, so it has no branch cut. As $\varepsilon\to0^{+}$ the two regularized terms in \eqref{eq:almost-done} approach the same real number when $|x|\neq at$, and they cancel. When $|x|=at$ the base approaches zero; the integer power produces a pole whose strength grows without bound, and the difference of the two terms concentrates into a linear combination of $\delta(at-|x|)$ and its derivatives. The fundamental solution is therefore supported on the sphere $|x|=at$.\smallskip

When $n$ is even, $\alpha$ is a negative half-integer. The function $z^{\alpha}$ has a branch cut along the negative real axis. As $\varepsilon\to0^{+}$ the base $(\varepsilon\mp iat)^{2}+|x|^{2}$ approaches the negative real number $-(a^{2}t^{2}-|x|^{2})$ from the lower and upper half-planes respectively. Because the exponent is a half-integer, the two regularized terms jump across the branch cut in opposite directions; their difference does not cancel but adds when $|x|<at$. The result is an algebraic function supported on the full ball $|x|<at$, understood in the finite-part sense of Remark~\ref{rem:fp} when $n\geq4$. For $n=2$ we have already obtained \eqref{eq:n2-final}; for higher even dimensions the exponent becomes more negative, giving higher-order algebraic singularities on the boundary.

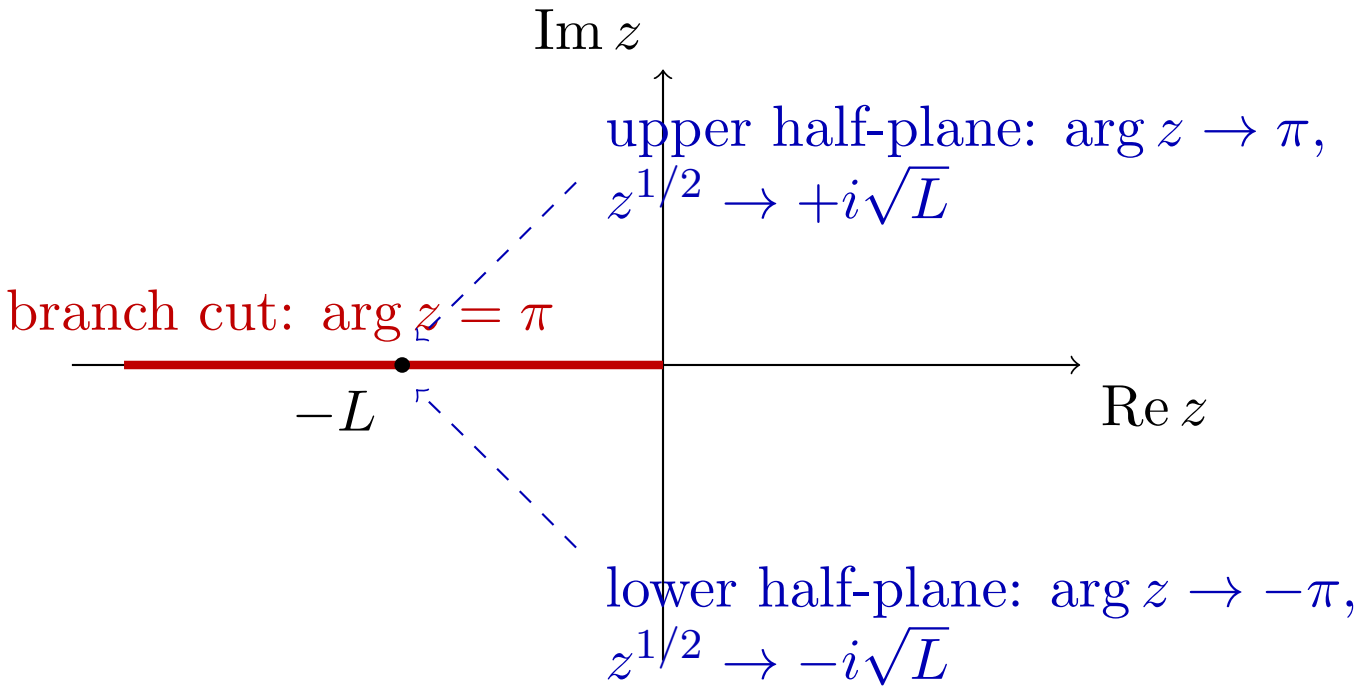
\begin{figure}[htbp]
\centering
\begin{tikzpicture}[scale=1.15]
  \draw[->] (-3.4,0) -- (2.4,0) node[below right] {$\operatorname{Re}z$};
  \draw[->] (0,-1.7) -- (0,1.7) node[above left] {$\operatorname{Im}z$};
  \draw[line width=1.6pt,red!75!black] (-3.1,0) -- (0,0);
  \node[red!75!black,above] at (-2.2,0.02) {branch cut: $\arg z=\pi$};
  \filldraw (-1.5,0) circle (1.1pt) node[below left=1pt] {$-L$};
  \draw[->,dashed,blue!70!black] (-0.5,1.05) .. controls (-1.05,0.5) .. (-1.42,0.14);
  \node[blue!70!black,align=left,anchor=west] at (-0.45,1.15)
    {upper half-plane: $\arg z\to\pi$,\\ $z^{1/2}\to+i\sqrt{L}$};
  \draw[->,dashed,blue!70!black] (-0.5,-1.05) .. controls (-1.05,-0.5) .. (-1.42,-0.14);
  \node[blue!70!black,align=left,anchor=west] at (-0.45,-1.5)
    {lower half-plane: $\arg z\to-\pi$,\\ $z^{1/2}\to-i\sqrt{L}$};
\end{tikzpicture}
\caption{The jump across the branch cut of $z^{\alpha}$ at $z=-L<0$. For $\alpha=1/2$ the two regularized bases $(\varepsilon\mp iat)^{2}+|x|^{2}$ approach $-L=-(a^{2}t^{2}-|x|^{2})$ from opposite half-planes, and the square roots jump to $\pm i\sqrt{L}$: their difference survives, producing the even-dimensional wake. For integer $\alpha$ the power is single-valued, the two limits coincide, and the terms cancel away from the light cone---this is Huygens' principle.}
\label{fig:branch}
\end{figure}

This is Huygens' principle in a nutshell: sharp wavefronts exist in odd dimensions because $(n-1)/2$ is an integer, and wakes exist in even dimensions because $(n-1)/2$ is a half-integer. Within the framework of \eqref{eq:almost-done}, this distinction is governed by the single-valuedness or branching of the complex power $z^{(n-1)/2}$ (Figure~\ref{fig:branch}), and the geometry of spheres and balls emerges as a derived feature.

\begin{remark}\label{rem:descent}
The recurrence in Lemma~\ref{lem:recurrence} also explains why Hadamard's method of descent can only relate dimensions of the same parity. Descent from $n+2$ dimensions to $n$ preserves the parity of the exponent $(n-1)/2$: if $(n+1)/2$ is an integer then so is $(n-1)/2$, and likewise for half-integers. Thus the dichotomy that descent exploits---sharp wavefronts versus wakes---is already visible in the single branch cut of $z^{(n-1)/2}$, without performing the descent integration over the extra variable that turns a solution in $n+2$ dimensions into one in $n$ dimensions.
\end{remark}

\begin{remark}[The Riesz connection]\label{rem:riesz}
The exponent bookkeeping of Lemma~\ref{lem:recurrence} is the elementary shadow of the Riesz distributions \cite{Riesz1949,Hormander1983}. Riesz's kernels
\[
R_{\alpha}(x,t)=c_{\alpha,n}\,\bigl(a^{2}t^{2}-|x|^{2}\bigr)_{+}^{(\alpha-n)/2}
\]
form a convolution semigroup $R_{\alpha}*R_{\beta}=R_{\alpha+\beta}$ on Minkowski space, and our closed form \eqref{eq:closed-form} is built from the same Lorentzian power $(A^{2}-B^{2})^{-(n-1)/2}$ that defines them: consecutive dimensions $n$ and $n+2$ correspond to Riesz parameters differing by $2$, i.e.\ to one step of fractional integration in the variable $a^{2}t^{2}-|x|^{2}$. The recurrence \eqref{eq:recurrence}, which lowers the dimension by two at the cost of exactly one power of $A^{2}-B^{2}$, is the computational skeleton of this fractional calculus, and the branching dichotomy of Section~2.4 is its analytic-continuation content. The present derivation may thus be read as a self-contained, one-variable-calculus route to the residue (i.e.\ $\alpha=n$) of the Riesz family.
\end{remark}

\section{Concluding Remarks}
The derivation presented in this article has three distinguishing features.\smallskip

First, it is \emph{self-contained}. No three-dimensional Kirchhoff formula, no table of Bessel integrals, no theory of tempered distributions, and no $n$-dimensional radial Fourier-transform identity are required. The ingredients are the Fourier inversion formula, single-variable calculus, the classical approximate identities for the Dirac delta, and the elementary recurrence relation of Lemma~\ref{lem:recurrence}.\smallskip

Second, it is \emph{transparent}. The reason that the fundamental solution is supported on a sphere in odd dimensions and on a full ball in even dimensions is not buried in a sequence of differential identities or in properties of special functions. It is visible in the single picture of the complex power $z^{(n-1)/2}$ jumping across its branch cut (Figure~\ref{fig:branch}). A student can draw this picture.\smallskip

Third, it is \emph{unified}. The same computation works in every integer dimension $n\ge 2$. The only difference between odd and even dimensions is the parity of $n$, which determines whether $(n-1)/2$ is an integer or a half-integer. The phenomenon is therefore not an accident of low dimensions but a structural consequence of the exponent $(n-1)/2$.\smallskip

Because the two- and three-dimensional cases fit comfortably on one board, the argument is well suited for a course on Fourier analysis or partial differential equations. The general $n$-dimensional framework shows that Huygens' principle is not a geometric curiosity but a theorem about branch cuts.

\section*{Acknowledgements}
This work is partially supported by the NSF of China 12471193, 2023 Qinglan Project of Jiangsu Province and the Jiangsu Provincial, Scientific Research Center of Applied Mathematics under Grant No. BK20233002.

\end{document}